\documentclass[11pt,reqno]{amsart}
\usepackage[T1]{fontenc}
\usepackage{lmodern}
\usepackage{amsmath,amssymb,amsthm}
\usepackage[a4paper,hmargin=28mm,vmargin=20mm]{geometry}
\usepackage[hidelinks]{hyperref}
\usepackage{microtype,needspace}
\renewcommand{\labelenumi}{\textnormal{(\arabic{enumi})}}
\newtheorem{lemma}{Lemma}[section]
\newtheorem{proposition}[lemma]{Proposition}
\newtheorem{corollary}[lemma]{Corollary}
\theoremstyle{plain}
\newtheorem*{theoremA}{Theorem A}
\newtheorem*{theoremB}{Theorem B}
\newtheorem*{theoremC}{Theorem C}
\newcommand{\D}{\mathbb D}
\newcommand{\gen}[1]{\langle #1\rangle_{\D}}
\newcommand{\orb}[1]{\overline{#1}}
\newcommand{\brgen}[1]{\langle #1\rangle_{\mathrm{br}}}
\newcommand{\inv}[1]{\overline{#1}}
\newcommand{\st}{\mathbin{\ast}}
\newcommand{\eqnumber}[1]{\eqno\hbox{\normalfont(#1)}}
\newcommand{\bigast}{\mathop{\raisebox{-.12ex}{\large$\ast$}}}
\DeclareMathOperator{\Aut}{Aut}
\DeclareMathOperator{\Soc}{Soc}
\DeclareMathOperator{\Sym}{Sym}
\DeclareMathOperator{\Hol}{Hol}
\newcommand{\Q}{\mathbb Q}
\newcommand{\Z}{\mathbb Z}
\newcommand{\N}{\mathbb N}
\newcommand{\Gcal}{\mathcal G}
\newcommand{\id}{\mathrm{id}}
\newcommand{\FinRes}[1]{\rho_{\mathrm f}(#1)}
\newcommand{\dom}{\operatorname{dom}}
\newcommand{\im}{\operatorname{im}}
\title[Infinite skew braces and simple Yang--Baxter solutions]{Infinite skew braces without proper non-zero sub-skew braces and simple Yang--Baxter solutions}
\author{Marco Trombetti}
\address{Dipartimento di Matematica e Applicazioni ``Renato Caccioppoli'', Universit\`a degli Studi di Napoli Federico II, Complesso Universitario Monte S. Angelo, Via Cintia, Napoli (Italy)}
\email{marco.trombetti@unina.it}

\begin{document}
\begin{abstract}
Ballester-Bolinches et al. (\emph{Adv. Math.}, 2024) proved that a non-zero finite skew brace without proper non-zero sub-skew braces is a trivial brace of prime order. This also follows from the Cauchy theorem of Truman (\emph{Bull. Lond. Math. Soc.}, 2026). The situation in the infinite case is much worse. In fact, our main result produces infinite skew braces without proper non-zero sub-skew braces whose multiplicative group is free of rank two. The additive group may be chosen to be either the direct sum of countably many copies of the additive group of rational numbers or a torsion-free non-abelian simple group with just two conjugacy classes. In the latter case the additive group may be required to contain an arbitrary prescribed countable torsion-free group. In both cases the non-zero elements of the skew brace form a simple solution of the Yang--Baxter equation. There are continuum many pairwise non-isomorphic skew braces and solutions of each kind.
\end{abstract}
\maketitle

\section{Introduction}

The study of set-theoretic solutions of the Yang--Baxter equation was proposed by Drinfel'd \cite{Drinfeld} in 1992. The work of Etingof, Schedler and Soloviev and of Gateva-Ivanova and Van den Bergh \cite{ESS,GIVdB} brought groups with bijective crossed homomorphisms into the study of these solutions. In 2007 Rump \cite{Rump07} introduced braces in connection with non-degenerate involutive solutions. Ten years later, Guarnieri and Vendramin \cite{GV} extended the notion of brace to that of skew brace in order to deal with non-degenerate solutions which need not be involutive.

A \emph{skew brace} is a set $B$ endowed with two group operations, usually denoted by $+$ and $\circ$, which are linked by the following (skew) distributive law:
\[
 a\circ(b+c)=a\circ b-a+a\circ c\qquad(a,b,c\in B).
\]
The two groups are called the \emph{additive group} and the \emph{multiplicative group} of $B$, respectively, and their common identity element is denoted by $0$. Neither group is required to be abelian. When $(B,+)$ is abelian, the skew brace is said to be of \emph{abelian type} (or simply a \emph{brace}). A \emph{sub-skew brace} of $B$ is a subset of $B$ which is a subgroup with respect to both operations. Every group can be regarded as a skew brace by taking the two operations to coincide; a skew brace of this kind is called \emph{trivial}. It is therefore natural to ask to what extent results concerning subgroups have analogues for sub-skew braces.

One of the oldest such results in the theory of finite groups is Cauchy's theorem (for its history see \cite{Meo}). If $p$ is a prime dividing the order of a finite group, then the group has a subgroup of order $p$. In particular, a non-trivial finite group with no proper non-trivial subgroups has prime order. In 2024 Ballester-Bolinches, Esteban-Romero, Jim\'enez-Seral and P\'erez-Calabuig \cite[Theorem~A]{BEJP} proved the corresponding assertion for skew braces: a non-zero finite skew brace without proper non-zero sub-skew braces is a trivial brace of prime order. It follows that every non-zero finite skew brace has a sub-skew brace of prime order, although this result does not specify which prime may occur.

The question whether a sub-skew brace of prescribed prime order exists was subsequently studied in connection with the classical theorems of Sylow and Hall \cite{Hall,Sylow}. Let $B$ be a finite skew brace of order $p^em$, where $p$ is a prime not dividing $m$. Caranti, Del Corso, Di Matteo, Ferrara and the author \cite{CDDFTsylow} proved the existence of sub-skew braces of order $p^e$ for several classes of skew braces. Cauchy's theorem for bi-skew and two-sided skew braces was also proved by Damele and P\'erez-Calabuig \cite{DP}. A sub-skew brace of order $p^e$ is called a \emph{Sylow $p$-sub-skew brace}. The general existence theorem for Sylow sub-skew braces was established by Truman \cite[Theorem~2.1]{Truman}, and another proof, based on the theory of trifactorised groups, was given by Ballester-Bolinches, P\'erez-Altarriba and P\'erez-Calabuig \cite{BPP}. Both papers also give existence theorems for Hall sub-skew braces when the two groups are soluble. Truman proved that a skew brace of order $p^e$ has sub-skew braces of order $p^i$ for all $0\leq i\leq e$ \cite[Corollary~2.2]{Truman}. Thus a finite skew brace of order divisible by $p$ contains a sub-skew brace of order $p$. In particular, if it has just two sub-skew braces, then it has order $p$ and is trivial, since the automorphism group of a cyclic group of order $p$ has order $p-1$. More recently, Ferrara and the author \cite{FT} proved an analogue of Sylow's third theorem: the number of Sylow $p$-sub-skew braces is congruent to $1$ modulo $p$.

In group theory the assertion about groups with just two subgroups holds without a finiteness assumption. Indeed, if $G$ is such a group and $1\ne x\in G$, then $G=\langle x\rangle$; moreover, $G$ cannot be infinite cyclic, since in that case $\langle x^2\rangle$ would be a proper non-trivial subgroup. The situation for infinite skew braces is rather different. The \emph{sub-skew brace generated} by an element $x$ of a skew brace $B$, which we shall denote by $\brgen x$, contains the cyclic subgroups generated by $x$ in $(B,+)$ and in $(B,\circ)$, but need not coincide with either of them. Thus the preceding argument for groups cannot be applied to skew braces.

There are nevertheless some restrictions on the structure of an infinite skew brace $B$ without proper non-zero sub-skew braces. Recall that the mapping
\[
 \lambda\colon(B,\circ)\longrightarrow\Aut(B,+),\qquad
 \lambda_a(b)=-a+a\circ b,
\]
is a group homomorphism. Every characteristic subgroup of $(B,+)$ is a sub-skew brace, so $(B,+)$ must be characteristically simple. In particular, if $(B,+)$ is abelian, it is either elementary abelian or torsion-free divisible. Such a skew brace is also \emph{Dedekind}, that is, each of its sub-skew braces is an \emph{ideal} (a kernel of a skew brace homomorphism). By \cite[Corollary~4.12]{CDDFT}, a Dedekind skew brace with infinite cyclic multiplicative group is trivial. Hence $(B,\circ)$ cannot be cyclic. We shall prove that the lower bound of two on the number of generators of $(B,\circ)$ is attained, even when $(B,+)$ is torsion-free.

The non-abelian case of our construction is related to a classical theorem of Higman, B.~H. Neumann and H.~Neumann \cite{HNN} (see also \cite[6.4.6]{Robinson}), according to which every countable torsion-free group can be embedded in a countable torsion-free group with just two conjugacy classes. Such a group, if non-trivial, is necessarily simple. We show that the overgroup can be chosen to be the additive group of a skew brace without proper non-zero sub-skew braces and with multiplicative group free of rank two. Moreover, there is an example of abelian type with the same multiplicative group.

In what follows $F_2$ denotes the free group of rank two, and $D^{(\N)}$ the direct sum of countably infinitely many copies of an abelian group $D$.

\begin{theoremA}
Let $T$ be a countable torsion-free group. There exists a countably infinite skew brace $B$ such that
\begin{enumerate}
\item $(B,\circ)\simeq F_2$ and $\brgen x=B$ for every $x\ne0$.
\item $\ker\lambda=0$ and every isomorphism between finitely generated subgroups of $(B,+)$ is the restriction of some $\lambda_a$, $a\in B$.
\end{enumerate}
Either of the following requirements on $N=(B,+)$ may be imposed.
\begin{enumerate}
\item[\textnormal{(i)}] $N\simeq\Q^{(\N)}$.
\item[\textnormal{(ii)}] $N$ is torsion-free, non-abelian and simple, has just two conjugacy classes and contains a subgroup isomorphic to $T$. Every isomorphism between finitely generated subgroups of $N$ is also induced by an inner automorphism of $N$.
\end{enumerate}
\end{theoremA}

In particular, Theorem~A answers negatively the question raised by Caranti, Del Corso, Di Matteo, Ferrara and the author \cite[Question~3.13, first part]{CDDFT} of whether every Dedekind skew brace is hypercentral. Indeed, the centre of each skew brace in Theorem~A is zero, as $\ker\lambda=0$. The construction is based on regular subgroups of the holomorph of the additive group. We use free products with amalgamation in the non-abelian case and direct sums of rational vector spaces in the abelian case.

We also consider the solutions associated with the skew braces in Theorem~A. A solution with more than one element is called \emph{simple} if its only proper non-degenerate homomorphic image has one element. The simplicity of solutions associated with finite simple braces was investigated by Ced\'o and Okni\'nski \cite{CO}; see also \cite{CJKV} for finite solutions which need not be involutive. The solutions which arise from our construction are simple in both the involutive and the non-involutive case. Furthermore, whereas the structure group of a finite non-degenerate involutive solution is torsion-free and abelian-by-finite (see \cite[p.~60]{Cedo}), and hence residually finite, the structure groups of our involutive solutions are not residually finite, although their permutation groups are free of rank two.

For a group $G$ we denote by $G'$ its \emph{derived subgroup} and by $\FinRes G$ its \emph{finite residual}, that is, the intersection of all its normal subgroups of finite index.

\Needspace{12\baselineskip}
\begin{theoremB}
Let $B$ satisfy \textnormal{Theorem~A} and put $X=B\setminus\{0\}$.
\begin{enumerate}
\item The solution associated with $B$ restricts to a non-degenerate simple, indecomposable and irretractable solution $(X,r)$. Its group of left permutations is free of rank two. The solution is involutive if and only if $B$ is of abelian type.
\item If $B$ is of abelian type, the permutation brace of $(X,r)$ is isomorphic to $B$ and the structure group $G=G(X,r)$ is torsion-free. Moreover
$$
 \begin{aligned}
 G&\simeq\Z^{(\N)}\rtimes F_2,& G/G'&\simeq\Z^3,\\
 \FinRes G&\simeq\Z^{(\N)},&G/\FinRes G&\simeq\Z\times F_2.
 \end{aligned}
$$
The least number of generators of $G$ is three.
\end{enumerate}
\end{theoremB}

Finally, the construction gives the following result.

\begin{theoremC}
In each of the two cases of \textnormal{Theorem~A} there are $2^{\aleph_0}$ pairwise non-isomorphic skew braces and $2^{\aleph_0}$ pairwise non-isomorphic solutions as in \textnormal{Theorem~B}. In case~\textnormal{(ii)} the group $T$ may be prescribed throughout.
\end{theoremC}

\section{Preliminaries}\label{sec:necessary}

We collect some elementary facts about skew braces and obtain necessary conditions on an infinite skew brace without proper non-zero sub-skew braces.

Throughout, maps are composed from right to left. The inverses of $a$ in $(B,+)$ and $(B,\circ)$ are denoted by $-a$ and $\inv a$, respectively. We write $\lambda(B)$ for the image of the homomorphism $\lambda$. For $X\subseteq B$ we denote by $\brgen X$ the intersection of all sub-skew braces of $B$ containing $X$ (the \emph{sub-skew brace generated by $X$}), and put $\brgen x=\brgen{\{x\}}$ for $x\in B$.

Let $B$ be a skew brace. A subgroup $C$ of $(B,+)$ is a sub-skew brace if and only if $\lambda_a(C)=C$ for all $a\in C$. Indeed, for $a\in C$ the identity
\[
 a\circ C=a+\lambda_a(C)
\]
shows that $a\circ C=C$ if and only if $\lambda_a(C)=C$. Since $0\in C$, the equality $a\circ C=C$ for all $a\in C$ is equivalent to $C$ being a subgroup of $(B,\circ)$.

The kernel $K=\ker\lambda$ is a sub-skew brace of $B$. In fact $K\trianglelefteq(B,\circ)$ and, if $a,b\in K$, then
\[
 a+b=a\circ b\in K,\qquad -a=\inv a\in K,
\]
since $a\circ(-a)=a+\lambda_a(-a)=0$. Thus $K$ is also a subgroup of $(B,+)$.

A \emph{left ideal} of $B$ is a subgroup of $(B,+)$ invariant under $\lambda(B)$; an \emph{ideal} is a left ideal which is normal in both groups. In particular, every left ideal is a sub-skew brace. A skew brace is \emph{simple} if it is non-zero and has no proper non-zero ideals. We shall use the words \emph{brace} and \emph{sub-brace} when the additive group is abelian. A skew brace is \emph{two-sided} if it also satisfies
\[
 (a+b)\circ c=a\circ c-c+b\circ c\qquad(a,b,c\in B).
\]

\subsection*{Restrictions in the infinite case}
We now determine some restrictions on the additive and multiplicative groups of infinite skew braces without proper non-zero sub-skew braces. In particular, we shall see that the number of multiplicative generators in Theorem~A cannot be reduced. Recall that a skew brace with just two sub-skew braces is Dedekind.

\begin{proposition}\label{prop:necessary}
Let $B$ be an infinite skew brace with just two sub-skew braces. Then $B$ is countable, $(B,+)$ is characteristically simple, $\ker\lambda=0$ and $(B,\circ)$ is not cyclic. If $B$ is of abelian type, then $Z(B,\circ)=0$ and $B$ is not two-sided. If $(B,+)$ is abelian and $(B,\circ)$ is finitely generated, then $(B,+)$ is a vector space of countably infinite dimension over a prime field.
\end{proposition}
\begin{proof}
For $x\ne0$ we have $B=\brgen x$. Starting with $\{0,x\}$ and adjoining at each step all sums, products and inverses for both operations gives an ascending sequence of finite sets. Its union is a sub-skew brace containing $x$, so it is $B$.

Every characteristic subgroup of $(B,+)$ is invariant under $\lambda(B)$ and hence is a left ideal. Thus $(B,+)$ is characteristically simple. Put $K=\ker\lambda$. As $K$ is a sub-skew brace, either $K=0$ or $K=B$. If $K=B$, both operations agree and the group has just two subgroups, contrary to its infinitude. Hence $K=0$. If $(B,\circ)$ were cyclic, it would be torsion-free and locally cyclic. By \cite[Corollary~4.12]{CDDFT} a Dedekind skew brace with torsion-free locally cyclic multiplicative group is trivial. Thus $K=B$, a contradiction.

Assume that $V=(B,+)$ is abelian. Let $0\ne a\in Z(B,\circ)$. Then $\lambda_a\ne1$, and $U=\{v-\lambda_a(v):v\in V\}$ is a non-zero subgroup of $V$. Since $\lambda_b\lambda_a=\lambda_a\lambda_b$, we have
$\lambda_b(v-\lambda_a(v))=\lambda_b(v)-\lambda_a(\lambda_b(v))$
for every $b\in B$. Thus $\lambda_b(U)=U$ and $U=V$. Choose $v$ with $a=v-\lambda_a(v)$. Then $a\circ v=v=0\circ v$, a contradiction.

If $B$ is two-sided, fix $a\ne0$. The maps $\alpha(b)=b\circ a-a$ and $\beta(b)=-a+a\circ b$ are additive by the two distributive laws. As $V$ is abelian, $\alpha-\beta$ is an endomorphism and $\ker(\alpha-\beta)=C_{(B,\circ)}(a)$. This centraliser is therefore a sub-skew brace. It contains $a$ and hence equals $B$, contrary to $Z(B,\circ)=0$.

If $x\in V$ has finite order $n>1$, take a prime $p\mid n$. Then $0\ne(n/p)x$ belongs to the characteristic subgroup $\{v\in V:pv=0\}$. This subgroup is $V$, so $V$ is a vector space over $\Z/p\Z$. Otherwise $V$ is torsion-free and each $nV$, $n\ge1$, is a non-zero characteristic subgroup. Thus $nV=V$ and multiplication by $n$ is bijective. Defining $(m/n)v$ to be the unique $w$ with $nw=mv$ makes $V$ a rational vector space. Indeed the vector space laws follow on multiplying by a common denominator and cancelling it.

Finally suppose that $(B,\circ)$ is finitely generated. Since $V$ is countably infinite and a finite-dimensional vector space over a finite field is finite, the only case to exclude is $V\simeq\Q^d$ with $1\le d<\infty$. Let $e_1,\ldots,e_d$ be a basis and $D=\Z e_1+\ldots+\Z e_d$. Take a finite set $F$ of multiplicative generators closed under multiplicative inverses. Clearing the denominators of the coordinates of $a$ and $\lambda_a(e_i)$ for all $a\in F$ and all $i$, choose $m\ge1$ with $ma\in D$ and $m\lambda_a(D)\le D$. Put $U=\bigcup_{j\ge0}m^{-j}D$. If $v\in m^{-j}D$ and $a\in F$, then $m^{j+1}(a\circ v)=m^j(ma)+m\lambda_a(m^jv)\in D$. Hence $a\circ U\subseteq U$. Starting at $0\in U$ and multiplying on the left by members of $F$ gives $B\subseteq U$. But for a prime $q\nmid m$ we have $e_1/q\notin U$, since $q\nmid m^j$ for every $j$. This contradiction proves the assertion.
\end{proof}

In particular two is the least possible number of multiplicative generators in Theorem~A. There is also a consequence for \cite[Question~3.13]{CDDFT}, which asks, in its first part, whether every Dedekind skew brace is hypercentral. In the notation of \cite[Section~2]{CDDFT},
$$
 \Soc(B)=\ker\lambda\cap Z(B,+),\qquad Z(B)=\Soc(B)\cap Z(B,\circ).
$$
A skew brace is \emph{hypercentral} if its upper central series reaches the whole skew brace. By Proposition~\ref{prop:necessary}, an infinite skew brace with just two sub-skew braces has $Z(B)=0$. Its upper central series starts at $0$. If a term is $0$, the next term is $Z(B/0)=0$, and at a limit ordinal the union of the preceding zero terms is zero. Thus the series never reaches $B$. Each skew brace in Theorem~A gives a negative answer to this question.

\subsection*{Free products and generalized free products}
We recall the facts about free products that will be used in the construction of the non-abelian examples. For the mapping property and the normal form of an element of a free product we refer to \cite[6.2.1 and 6.2.3]{Robinson}. In particular, if $G=\bigast_{i\in I}G_i$, each non-identity element of $G$ has a unique \emph{reduced expression} as a product of non-identity elements of the factors, with successive elements belonging to different factors. We call these elements the \emph{syllables} of the reduced word. If $H_i\le G_i$ for every $i\in I$, then
\[
 \langle H_i\mid i\in I\rangle=\bigast_{i\in I}H_i
\]
as an internal free product, since a non-empty reduced word in the $H_i$ is also reduced in the $G_i$. Moreover an element of $G$ belongs to this subgroup if and only if every syllable belonging to $G_i$ lies in $H_i$. A factor may be omitted by taking $H_i=1$. Factors may also be grouped together in any partition of $I$: the mapping property gives inverse homomorphisms between the original free product and the free product of the groups generated by the factors in each part of the partition, since the maps in both directions fix all $G_i$.

Let $A$ and $R$ be groups with a common subgroup $D$ (or with specified isomorphic copies of $D$). The \emph{free product $A*_D R$ with amalgamated subgroup $D$}, also called a \emph{generalized free product}, is obtained from $A*R$ by factoring out the normal closure of the elements $d_A d_R^{-1}$, $d\in D$, where $d_A$ and $d_R$ denote the two images of $d$. By the normal form theorem \cite[6.4.1 and 6.4.2]{Robinson}, the factors embed and meet in $D$. Every element outside $D$ has an expression $d g_1\cdots g_n$ with $d\in D$, $n\ge1$, and the $g_i$ alternately in $A\setminus D$ and $R\setminus D$; conversely such a product does not belong to $D$. We shall also use the fact that a generalized free product of torsion-free groups is torsion-free \cite[6.4.3 and 6.4.4]{Robinson}.

The quotient description gives the following mapping property. If $f\colon A\to G$ and $g\colon R\to G$ are homomorphisms to a group $G$ and agree on $D$, the homomorphism $A*R\to G$ extending $f,g$ annihilates each $d_A d_R^{-1}$ and hence its normal closure. It therefore induces a homomorphism $A*_D R\to G$ extending $f,g$. This homomorphism is unique since $A,R$ generate $A*_D R$.

\begin{lemma}\label{lem:amalgam}
Let $A_0,A_1,A_2,R$ be groups and let $D$ be a common subgroup of $A_0$ and $R$.
\begin{enumerate}
\item[\textnormal{(i)}] If $A_0\le A_1$, the homomorphism $A_0*_D R\to A_1*_D R$ induced by the inclusion of $A_0$ and the identity on $R$ is a monomorphism.
\item[\textnormal{(ii)}] There is an isomorphism
\[
 (A_0*A_2)*_D R\simeq (A_0*_D R)*A_2
\]
which is the identity on $A_0,A_2,R$, with the factors identified with their natural images.
\end{enumerate}
\end{lemma}
\begin{proof}
For (i), the homomorphism exists by the mapping property. Its restriction to $D$ is injective. If an element is outside $D$, express it as $d g_1\cdots g_n$ as above. Since $A_0\setminus D\subseteq A_1\setminus D$, the same expression in $A_1*_D R$ has alternating syllables outside $D$ and hence does not belong to $D$. Thus the kernel is trivial.

For (ii), put $G=(A_0*A_2)*_D R$ and $H=(A_0*_D R)*A_2$. The inclusions of $A_0,A_2$ in $H$ induce a homomorphism $A_0*A_2\to H$ which agrees on $D$ with the inclusion of $R$. Hence there is a homomorphism $G\to H$ which is the identity on $A_0,A_2,R$. Similarly the inclusions of $A_0,R$ in $G$ agree on $D$, giving a homomorphism $A_0*_D R\to G$, and together with the inclusion of $A_2$ this gives a homomorphism $H\to G$. Both composites fix each of the three subgroups elementwise. These subgroups generate $G$ and $H$, so the composites are the identity maps.
\end{proof}

\section{Regular subgroups of holomorphs}\label{sec:setup}

To prove Theorem~A we shall construct a countably infinite torsion-free group $N$ and a regular subgroup of its holomorph freely generated by two automorphisms of a suitable overgroup of $N$. The group $N$ will be the additive group of the resulting skew brace. In case (i) we work with rational vector spaces, and in case (ii) with torsion-free groups. The group $N$ is allowed to increase in the course of the construction.

In Sections~\ref{sec:setup}--\ref{sec:construction} we write the operation of $N$ multiplicatively, with identity $1$, and retain $\circ$ for the second operation of a skew brace. In particular $x^n$ in this notation means $nx$ in additive notation.

\subsection*{Notation}
We shall use the following conventions to treat the two cases simultaneously.
$$
\begin{array}{c|c|c}
 &\D=\Q&\D=\Z\\ \hline
 \text{groups under consideration}&\text{rational vector spaces}&\text{torsion-free groups}\\
 \gen{S}&\text{linear span of }S&\text{subgroup generated by }S\\
 A\st C&\text{direct sum}&\text{free product}\\
 x^q\ (q\in\D)&\text{scalar multiple }qx&\text{ordinary power}
\end{array}
$$
In the rational case all subgroups used in the construction are subspaces, and finite generation means finite dimension. In particular $\gen e$ is one-dimensional in this case and infinite cyclic in the other. We use $A\st C$ for an internal product only when the natural map from the indicated external product is one-to-one. In the rational case $1$ denotes the identity in multiplicative notation. A factor is said to \emph{occur} in an element of a free product if a syllable of its reduced word belongs to that factor. In a direct sum this means that the corresponding coordinate is non-zero; references to syllables have this meaning in the rational case. The results on free products in Section~\ref{sec:necessary} apply in the group case; the corresponding assertions for direct sums follow from the uniqueness of the decomposition into coordinates.

For the moment let $N$ be any countable group of the chosen kind and let $e$ generate a copy of $\D$ independent of $N$. Put
$$
 W=\gen e\st N,\qquad \Omega=eN,\qquad
 P(a,A)=\gen{ea,A}\quad(a\in N,\ A\leq N).
$$
By the mapping property of the free product (or of the direct sum), the substitutions $e\mapsto ea$ and $e\mapsto ea^{-1}$ fixing $N$ define endomorphisms of $W$. Their composites fix $e$ and every element of $N$, so they are inverse automorphisms. Thus $W=\gen{ea}\st N$ and
$$
 P(a,A)=\gen{ea}\st A,\qquad P(a,A)\cap N=A,\qquad
 P(a,A)\cap\Omega=eaA.
$$
Indeed $ev=(ea)(a^{-1}v)$ belongs to $P(a,A)$ precisely when $a^{-1}v\in A$. For example, in the rational case $P(a,A)=\Q(e+a)\oplus A$ and its intersection with $\Omega$ is the affine subspace $e+a+A$. In the group case the equalities above follow from the reduced word for $(ea)(a^{-1}v)$ in $\gen{ea}\st N$.

An isomorphism $A\to C$ and the assignment $ea\mapsto ec$ determine an isomorphism $P(a,A)\to P(c,C)$. Our \emph{partial isomorphisms} of $W$ have one of the following forms.
$$
 A\longrightarrow C\quad(A,C\leq N),\qquad
 P(a,A)\longrightarrow P(c,C),\quad ea\mapsto ec,\quad A\mapsto C.
 \eqnumber{1}
$$
In each case the map carries the intersection of its domain with $\Omega$ onto the corresponding intersection of its image. The first kind has no point of $\Omega$ in its domain.

An automorphism $g$ of $W$ with $g(N)=N$, $g(e)=ea$ acts on $\Omega$ by $ev\mapsto ea\,g(v)$. Under $ev\leftrightarrow v$ these automorphisms form the \emph{holomorph} $\Hol(N)=N\rtimes\Aut(N)$. In fact, $g$ is determined by $(a,g|_N)$, every such pair occurs, and the product is $(a,L)(c,M)=(aL(c),LM)$. The inverse pair is $(L^{-1}(a^{-1}),L^{-1})$. The action is faithful, since fixing $e$ and every $ev$ fixes each $v$.

A permutation group is \emph{regular} if for each ordered pair of points there is exactly one element sending the first to the second. If a subgroup $G$ is regular on $\Omega$, let $g_a$ be the unique element sending $e$ to $ea$. The correspondence with skew braces is \cite[Theorem~4.2]{GV}. In our notation it takes the form
$$
 a\circ v=a\,g_a(v),\qquad g_{a\circ v}=g_ag_v,\qquad
 \lambda_a=g_a|_N. \eqnumber{2}
$$
In fact $g_ag_v(e)=g_a(ev)=ea\,g_a(v)=e(a\circ v)$, proving the middle equality by regularity. Thus $a\mapsto g_a$ carries $\circ$ bijectively onto multiplication in $G$, so $(N,\circ)$ is a group. Since $g_a|_N$ is an automorphism,
$$
 a\circ(vw)=a\,g_a(v)g_a(w)=(a\circ v)a^{-1}(a\circ w).
$$
Hence (2) defines a skew brace. If $a,v$ lie in a sub-skew brace $C$, then $a^{-1}(a\circ v)=g_a(v)\in C$.

\subsection*{The orbits of the first generator}
In the construction the first generator $s$ will be an automorphism from the outset; the second generator $t$ will initially be an isomorphism between finitely generated subgroups. We impose conditions on these maps which will imply freeness of the resulting group and allow us to enlarge the domain and image of $t$.

Let $s$ be an automorphism of $W$ with $s(N)=N$, $s(e)\in\Omega$. We require that for each finitely generated $L\le W$ there is an integer $d(L)\ge1$ such that
$$
 \gen{L,s^iL}=L\st s^iL\qquad\text{if }|i|\ge d(L). \eqnumber{3}
$$
In particular $s^jL\cap L=1$ for $|j|\ge d(L)$. If $s^j(z)=z\ne1$ and $j\ne0$, taking a sufficiently large multiple of $j$ contradicts this assertion for $L=\gen z$. Also, any orbit of $s$ meets $L\setminus\{1\}$ in a finite set. Indeed if $s^i(z),s^j(z)\in L\setminus\{1\}$ then $|i-j|<d(L)$.

Fix $b\in N$ and a partial isomorphism $t\colon P(1,A)\to P(b,C)$ of the second kind, with $t(e)=eb$ and $A,C$ finitely generated. We shall extend $N,s,t$ retaining all their old values. Write $\orb z$ for the orbit of $z\in\Omega$ under $\langle s\rangle$. Form the graph $\Gamma$ with vertices these orbits and one edge
$$
 \orb z\longrightarrow\orb{t(z)}\qquad(z\in\dom t\cap\Omega).
$$
We use both directions of an edge. Distinct arguments give distinct edges even if their ends coincide. A loop and a pair of parallel edges count as cycles. We require
\begin{itemize}
\item[(4)] $\Gamma$ is a forest and each of its components is finite.
\end{itemize}
Only finitely many edges start or end at a given vertex, by (3) applied to $\dom t$ and $\im t$. We call the data $(N,e,s,t)$ \emph{admissible} if (3) and (4) hold. An \emph{extension} consists of admissible data $(N^*,e,s^*,t^*)$ with $N\le N^*$, $s^*|_W=s$ and $t^*|_{\dom t}=t$. We identify $W$ with its natural copy in $\gen e\st N^*$. Old vertices remain distinct, since $s$ and $s^{-1}$ retain their values on $W$. We keep the letters $s,t$ for extended maps when no confusion can arise.

In a \emph{regular completion} both maps extend to automorphisms of a group $\gen e\st N^*$ preserving $N^*$ and acting together regularly on $eN^*$. In a completion the domains can be infinitely generated and (4) is no longer required. A word in partial maps is \emph{defined at a point} if each letter in turn, from right to left, is defined at the preceding value. Its value is unchanged by any extension or completion, since an extension of an injective map also extends its inverse on the old image.

\subsection*{The graph and the action}
On $\Omega$ the edges $z\longrightarrow s(z)$ form disjoint doubly infinite paths, since no non-zero power of $s$ fixes a point of $\Omega$. Contracting each of these paths to a vertex and retaining the $t$-edges gives $\Gamma$.

We shall use the following elementary observation. If edges are added to a forest, the resulting graph contains a cycle if and only if the graph obtained by contracting the old components contains a cycle. A cycle after contraction lifts by joining the successive ends in each old tree by the unique path between them. Conversely a cycle before contraction must use new edges and projects to a non-empty closed walk with no repeated edge. A shortest non-empty closed part of this walk is a cycle. When the old components are finite, the new components are finite if and only if the components after contraction are finite, since each is replaced by the union of its old components.

\begin{lemma}\label{lem:tree}
Let $s,t$ be permutations of a non-empty set $\Omega$, and assume that no non-zero power of $s$ fixes a point. Form the multigraph with vertices the $\langle s\rangle$-orbits and one edge from $\orb z$ to $\orb{t(z)}$ for each $z\in\Omega$, retaining loops and parallel edges. If this graph is a tree, $\langle s,t\rangle$ is freely generated by $s,t$ and acts regularly on $\Omega$.
\end{lemma}
\begin{proof}
Join $z$ to $s(z)$ and to $t(z)$ for each $z\in\Omega$, retaining loops and repetitions. The graph on $\Omega$ with both kinds of edges is connected, since each $s$-orbit is connected and the contracted graph is connected. It has no cycle by the preceding observation. Reading the letters of a word from right to left gives a walk. In a non-empty closed walk in a tree, choose a vertex at maximum distance from the starting point. Its predecessor and successor are both its unique neighbour nearer the starting point. Thus two successive letters are inverse and no non-empty reduced word fixes a point. Connectedness gives transitivity. If two group elements have the same value at one point, their quotient fixes that point and hence is the identity.
\end{proof}

\subsection*{Enlarging the group}
We next show how to enlarge an admissible group while retaining the action of $s$. We shall then extend $t$ to include any prescribed finite set in its domain and image.

\begin{lemma}\label{lem:attach}
Let $(N,e,s,t)$ be admissible, let $C$ be a finitely generated subgroup of $N$, and let $R$ be a countable rational vector space if $\D=\Q$, or a countable torsion-free group if $\D=\Z$, containing a copy of $C$ as a subspace or subgroup, respectively. There is an admissible extension $(N^*,e,s^*,t)$, with $N^*$ countable and torsion-free, in which copies $R_j$ of $R$, $j\in\Z$, satisfy
$$
 s^*(R_j)=R_{j+1},\qquad R_j\cap\gen{N,R_i\ (i\ne j)}=s^jC.
$$
The copy of $C$ in $R_0$ is identified with $C$. Moreover $N^*=\gen{N,R_j\ (j\in\Z)}$; if $C=1$, the product is internal:
$$
 N^*=N\st\Bigl(\bigast_{j\in\Z}R_j\Bigr).
$$
The graph of the extension is obtained from the graph of $(N,e,s,t)$ by adjoining isolated vertices.
\end{lemma}
\begin{proof}
We retain the letter $s$ for its extension. For $\D=\Q$ write $R=C\st D$ by choosing a basis of a complement. Take $N^*=N\st(\bigast_{j\in\Z}D_j)$, where the $D_j$ are copies of $D$, set $R_j=s^jC\st D_j$ and let $s$ shift $D_j$ onto $D_{j+1}$.

For $\D=\Z$ take copies $R_j$ of $R$ and write $\iota_j\colon R\to R_j$ for the isomorphism identifying $R$ with $R_j$. For each finite $J\subseteq\Z$, form a group $N_J$ from $N$ by adjoining the $R_j$, $j\in J$, one at a time, identifying $\iota_j(c)$ with $s^j(c)$ for $c\in C$. At each step the old group embeds in the new one and the new factor meets the old group in precisely $s^jC$, by \cite[6.4.2]{Robinson}. Each $N_J$ is generated by $N$ and the indicated $R_j$ and has the relations of these groups together with
\[
 \iota_j(c)=s^j(c)\qquad(c\in C,\ j\in J).
\]
Consequently any order of adjoining the factors gives the same group up to an isomorphism which is the identity on all indicated factors: the homomorphisms in both directions are induced by the identity maps on $N,R_j$, by the mapping property, and their composites fix the generating subgroups. If $J\subseteq K$ are finite, we may adjoin the factors indexed by $J$ first, so the natural map $N_J\to N_K$ is a monomorphism. Along an enumeration of $\Z$ we thus obtain an ascending sequence of groups; let $N^*$ be its union. Every $N_J$ embeds in $N^*$, and $N^*$ has the relations just displayed for all $j\in\Z$, since each relation involving finitely many of the factors already holds in a finite enlargement.

Fix $j\in\Z$. If $x\in R_j\cap\gen{N,R_i\ (i\ne j)}$, then $x\in N_J$ for a finite set $J$ not containing $j$. Within $N_{J\cup\{j\}}=N_J*_{s^jC}R_j$ we have $x\in s^jC$ by \cite[6.4.2]{Robinson}. The converse inclusion follows from $s^jC\le N$. This proves the asserted intersection; for $\D=\Q$ it follows by comparing the coordinates in the summands $D_i$. Each finite enlargement in the group case is torsion-free by \cite[6.4.4]{Robinson}. Since its generating set is countable, it is countable, and hence $N^*$ is countable and torsion-free. The same assertions hold for the countable direct sum in the rational case. In each case $N^*$ is generated by $N$ and the $R_j$. When $C=1$, the finite enlargements in the group case are ordinary free products, and any reduced word in the entire family involves only finitely many factors; it remains non-identity in the union. This proves the asserted internal free product. For vector spaces, $C=1$ means $D=R$, and the displayed direct sum for $N^*$ gives the assertion.

In the group case extend $s|_N$ by the maps $\iota_{j+1}\iota_j^{-1}\colon R_j\to R_{j+1}$. The maps agree on each identified subgroup because both images of $\iota_j(c)=s^j(c)$ are $s^{j+1}(c)$. They therefore define an endomorphism of $N^*$, by the mapping property on the finite enlargements and passage to their union. The maps $s^{-1}|_N$ and $\iota_{j-1}\iota_j^{-1}$ define its inverse by the same argument. In either construction retain $s(e)=ea$ with $a\in N$. On $W^*=\gen e\st N^*$ this gives an automorphism: the inverse on $N^*$ is the inverse just constructed, and on $e$ is given by $e\mapsto e\,s^{-1}(a^{-1})$. The two composites fix $e$ and $N^*$ elementwise.

We verify (3). A finite set in $W^*=\gen e\st N^*$ lies in a group
$$
 L^*=\gen{L,R_j\ (j\in J)},\qquad
 L\le W,\quad |J|<\infty,\quad s^jC\le L\quad(j\in J),
$$
with $L$ finitely generated. Take the old elements occurring in expressions for the given elements and adjoin generators of the finitely many $s^jC$. If $J$ is empty, use (3) in $W$. Otherwise take $|h|\ge\max\{d(L),1+\max J-\min J\}$. Then $J\cap(h+J)=\varnothing$ and $\gen{L,s^hL}=L\st s^hL$. We claim that
$$
 \gen{L^*,s^hL^*}=L^*\st s^hL^*.
$$
For vector spaces the extra summands $D_j$ and $D_{h+j}$ have distinct indices, proving the claim.

For groups, first note that adjoining $R_j$ to $N$ before taking the free product with $\gen e$ gives the same group as adjoining $R_j$ to $W$: apply Lemma~\ref{lem:amalgam}(ii) with $A_0=N$, $A_2=\gen e$ and $D=s^jC$, and repeat for each of the finitely many indices in question.

Start with $L\ast s^hL\le W$. Adjoin the $R_j$ for $j\in J$ one at a time, amalgamating $s^jC\le L$. By Lemma~\ref{lem:amalgam}(i) each product embeds in the corresponding enlargement of $W$. By Lemma~\ref{lem:amalgam}(ii) the resulting subgroup is $L^*\ast s^hL$: at each step only the factor containing $L$ is enlarged, since the amalgamated subgroup is contained in $L$. Next adjoin the $R_{h+j}$ for $j\in J$ along $s^{h+j}C\le s^hL$. These copies have not occurred in the preceding products since $J\cap(h+J)=\varnothing$. The same two parts of the lemma, now with the factors interchanged, give the subgroup $L^*\ast s^hL^*$, proving the claim. If $M$ is the subgroup generated by the original finite set, then $M\le L^*$ and $s^hM\le s^hL^*$. The reduced word criterion in Section~\ref{sec:necessary} gives $\gen{M,s^hM}=M\st s^hM$ (and in the rational case the sum is direct). This proves (3). As $s$ and its inverse preserve the old $W$, no new $s$-orbit meets $W$, and no new $t$-edges occur since $t$ is unchanged. Hence the new vertices are isolated and (4) holds.
\end{proof}

\begin{lemma}\label{lem:enlarge}
Let $(N,e,s,t)$ be admissible and let $F$ be a finite subset of $N$. There is an extension with $F\subseteq\dom t\cap\im t$. Distinct old components remain distinct.
\end{lemma}
\begin{proof}
For either $t$ or $t^{-1}$ write the map under consideration as $P(a,A)\to P(c,C)$, $ea\mapsto ec$, $v\mapsto\varphi(v)$ for $v\in A$. Put $D=\gen{A,F}$. Take an isomorphic copy $R$ of $D$, regarding its copy of $A$ as $C$ by $\varphi$. Lemma~\ref{lem:attach} gives an isomorphism $\psi\colon D\to R_0$ extending $\varphi$ with $R_0\cap N=C$. Extend the given map to $P(a,D)$ by $ea\mapsto ec$ and $\psi$ on $D$.

The new edges have arguments $eav$ and ends $ec\psi(v)$, $v\in D\setminus A$. Their ends are outside $eN$, because $\psi(v)\notin C$. They lie in distinct $s$-orbits. Indeed, if $s^j(ec\psi(v))=ec\psi(w)$ then
$$
 s^j(\psi(v))\psi(w)^{-1}=s^j(ec)^{-1}ec\in N.
$$
If $j\ne0$, we obtain
$$
 s^j(\psi(v))\in R_j\cap\gen{N,R_0}=s^jC,
$$
by Lemma~\ref{lem:attach}. This contradicts $\psi(v)\notin C$. For $j=0$ we have $v=w$. Thus the new edges attach distinct isolated vertices to the old ones, finitely many per vertex by (3) applied to $P(a,D)$. This preserves (4) and joins no old components. First take the map $t$, then take the inverse of its extension and invert the result. Reversing the direction of all edges does not affect the components.
\end{proof}

\section{Realising isomorphisms by words}\label{sec:prescribing}

The purpose of this section is to realise a prescribed isomorphism between finitely generated subgroups of $W$ by a word in the two generators. The same extension argument will allow us to join two components of the graph and thus obtain a transitive action.

Given admissible data $(N,e,s,t)$ and a partial isomorphism $\tau\colon D\to E$ of either kind in (1), let $\Gamma(\tau)$ be obtained from $\Gamma$ by adjoining the edges $\orb x\longrightarrow\orb{\tau(x)}$ for $x\in D\cap\Omega$. We want a word whose restriction to $D$ is $\tau$. For $x\in D\cap\Omega$ such a word necessarily joins $\orb x$ to $\orb{\tau(x)}$. The difficulty is to avoid joining any further old components. In fact to prescribe $t$ on a set of generators one must also prescribe it on all their products.

\begin{lemma}\label{lem:word}
Let $(N,e,s,t)$ be admissible and let $\tau\colon D\to E$ be an isomorphism of one of the two kinds in \textnormal{(1)}, with $D,E\le W$ finitely generated. Let $\Gamma(\tau)$ be the graph obtained from the graph of $(N,e,s,t)$ by adjoining, for each $x\in D\cap\Omega$, an edge from $\orb x$ to $\orb{\tau(x)}$. Suppose $\Gamma(\tau)$ is a forest with finite components. There is an admissible extension in which the word
$$
 w=s^{-j}t^{-1}s^{-k}t s^k t s^i \eqnumber{5}
$$
is defined on $D$ and agrees there with $\tau$. Two old vertices are connected in the extended graph if and only if they are connected in $\Gamma(\tau)$. The positive integers $i,j,k$ may be chosen the same for any given finite list of such maps on the same initial group, taking a separate extension for each map.
\end{lemma}
\begin{proof}
Write $P=\dom t$ and $Q=\im t$. Take a finitely generated $L\le W$ containing $P,Q,D,E$. Choose $i\ge d(L)$ and put $L_1=\gen{L,s^iL}$. Next choose $j\ge\max\{i+1,d(L_1)\}$ and put $L_2=\gen{L_1,s^jL_1}$. By (3),
$$
 L_1=L\st s^iL,\qquad L_2=L_1\st s^jL_1.
$$
Since $P\le L$, $s^iD\le s^iL$ and $s^jE\le s^jL_1$, it follows that
$$
 P_1=\gen{P,s^iD,s^jE}=P\st s^iD\st s^jE.
$$

\smallskip
\noindent\emph{The first extension of $t$.}
We first send $s^iD$ and $s^jE$ onto separate copies $U_0$ and $V_0$. We shall then send a translate of $U_0$ onto the corresponding translate of $V_0$. The inverse of the extended map on $V_0$ will take us back to $s^jE$.
We enlarge $W$ so that
$$
 W^*=W\st\Bigl(\bigast_{l\in\Z}(U_l\st V_l)\Bigr),
 \qquad s(U_l)=U_{l+1},\quad s(V_l)=V_{l+1}, \eqnumber{6}
$$
where $U_0,V_0$ are copies of $D,E$ respectively, of the same kinds as the original subgroups in (1). Here are the details of the choice of these copies.

If $D,E\le N$, apply Lemma~\ref{lem:attach} with $C=1$ and $R$ a product of copies of $D$ and $E$. Use these copies and their translates for $U_l,V_l$. If $D=P(a,A)$ and $E=P(c,C_0)$, use instead
$$
 R=\gen u\st A^*\st\gen v\st C_0^*,
 \qquad A^*\simeq A,\quad C_0^*\simeq C_0
$$
with trivial amalgamated subgroup. Put $U_0=\gen{eu,A^*}$, $V_0=\gen{ev,C_0^*}$ in $W^*$, and $U_l=s^lU_0$, $V_l=s^lV_0$. To verify (6), write $u_l=s^l(u)$ and $v_l=s^l(v)$. The substitution
$$
 u_l\mapsto s^l(e)u_l,\qquad v_l\mapsto s^l(e)v_l\qquad(l\in\Z)
$$
fixing $W$ and all copies of $A^*,C_0^*$ defines an endomorphism by the mapping property. The substitutions $u_l\mapsto s^l(e)^{-1}u_l$, $v_l\mapsto s^l(e)^{-1}v_l$, fixing the same subgroups, define another endomorphism. The composites fix the generating subgroups elementwise, so the two maps are inverse automorphisms. The original decomposition with factors $\gen{u_l},\gen{v_l}$ and the shifted copies of $A^*,C_0^*$ is a free product by Lemma~\ref{lem:attach} with $C=1$ (or a direct sum in the rational case). Its image under the indicated automorphism is (6), after grouping the factors with the same index as explained in Section~\ref{sec:necessary}. Condition (3) holds by Lemma~\ref{lem:attach}.

Choose isomorphisms $\alpha\colon D\to U_0$ and $\beta\colon E\to V_0$ of the indicated kinds, sending $ea$ to $eu$ and $ec$ to $ev$ in the second case. Define
$$
 \begin{aligned}
 t_1\colon P_1&\longrightarrow Q_1=Q\st U_0\st V_0,\\
 t_1|_P&=t,\qquad t_1(s^ix)=\alpha(x),\qquad
 t_1(s^jy)=\beta(y)\quad(x\in D,\ y\in E).
 \end{aligned} \eqnumber{7}
$$
The three constituent isomorphisms in (7) induce a homomorphism by the mapping property. Their inverses induce its inverse, by the two product decompositions.

We check that the resulting map has the required form on $\Omega$. In general, a subgroup generated by $e$, some $ea_h$ and a subgroup $A_0\le N^*$ has the following description. If the images are respectively $eb$, $ec_h$ and $C_1\le N^*$, then
$$
 \begin{aligned}
 \gen{e,ea_1,\ldots,ea_m,A_0}
     &=P(1,\gen{a_1,\ldots,a_m,A_0}),\\
 \gen{eb,ec_1,\ldots,ec_m,C_1}
     &=P(b,\gen{b^{-1}c_1,\ldots,b^{-1}c_m,C_1}).
 \end{aligned}
$$ The isomorphism sends $a_h=e^{-1}(ea_h)$ to $(eb)^{-1}(ec_h)=b^{-1}c_h$, so it maps the intersections with $N^*$ onto one another. This applies to (7), since $s$ preserves $N$ and $\Omega$, and also to the extension below.

For $z\in P_1\setminus P$ the expression for $t_1(z)$ in (6) contains a syllable from $U_0$ or $V_0$ and none from $U_l,V_l$ with $l\ne0$. Indeed (7) maps the three factors bijectively to the three indicated factors. Thus $t_1(z)\notin W$, and $s^h t_1(z)=t_1(z')$ with $z'\in P_1\setminus P$ implies first $h=0$ and then $z=z'$. The new edges attach distinct isolated vertices to old vertices. Only finitely many attach at each vertex by (3) for $P_1$. The graph $\Gamma_1$ so obtained satisfies (4) and induces the old connectedness relation on the old vertices.

\smallskip
\noindent\emph{The second extension of $t$.}
Choose $k\ge d(L_2)$. Since $P_1,Q\le L_2$, condition (3) gives
$$
 s^{-k}P_1\cap Q=1,\qquad s^{-k}Q\cap Q=1. \eqnumber{8}
$$
Put $f=\beta\tau\alpha^{-1}\colon U_0\to V_0$. The factors $P_1,U_k$ generate their free product (or direct sum), and so do $Q_1,V_k$, by (6) and the subgroup criterion in Section~\ref{sec:necessary}, since $P_1\le W$ and $Q_1\le W\st U_0\st V_0$. Extending the isomorphisms on the two factors gives the isomorphism
$$
 \begin{aligned}
 t_2\colon P_1\st U_k&\longrightarrow Q_1\st V_k,\\
 t_2|_{P_1}&=t_1,\qquad t_2(s^ku)=s^kf(u)\quad(u\in U_0).
 \end{aligned} \eqnumber{9}
$$
Put $\Omega^*=eN^*$. In the first case $U_k,V_k\le N^*$. In the second we have $f(eu)=ev$, $f(A^*)=C_0^*$, so (9) sends $s^k(eu)\in\Omega^*$ to $s^k(ev)\in\Omega^*$ and $s^k A^*$ onto $s^k C_0^*$. The two displayed subgroup equalities for (7) therefore show that $t_2$ has the required form.

\smallskip
\noindent\emph{Claim 1.} The new edges with arguments in $U_k\cap\Omega^*$ have exactly the effect on old components of the edges of $\tau$.

For $x\in D\cap\Omega$ the corresponding edge has ends
$$
 \orb{s^k\alpha(x)}=\orb{\alpha(x)},\qquad
 \orb{s^k\beta\tau(x)}=\orb{\beta\tau(x)}.
$$
By (7) these vertices lie in the $\Gamma_1$-components of $\orb x$ and $\orb{\tau(x)}$, respectively. Conversely $s^k\alpha$ maps $D\cap\Omega$ bijectively onto $U_k\cap\Omega^*$. On contracting the components of $\Gamma_1$, the new edges therefore correspond one-to-one, with the same ends and multiplicities, to the edges of $\tau$ after contraction of the components of $\Gamma$. Indeed distinct old components are still distinct in $\Gamma_1$. The hypothesis on $\Gamma(\tau)$ and the contraction argument in Section~\ref{sec:setup} prove the claim and give (4) for these edges.

\smallskip
\noindent\emph{Claim 2.} Each remaining new edge joins two isolated vertices of $\Gamma_1$. No two of these edges have a common vertex, and none meets an edge of Claim~1.

Let $z$ be its argument and $z'=t_2(z)$. Both $P_1$ and $U_k$ occur in $z$, so both $Q_1$ and $V_k$ occur in $z'$. With respect to (6), $z$ contains syllables from $W$ and $U_k$ only, with at least one of each. Its $W$-syllables lie in $P_1$. The element $z'$ contains a syllable from $V_k$ and at least one from $W,U_0,V_0$. All its syllables from $W$ belong to $Q$. This follows by expanding the non-identity $Q_1$-syllables between successive $V_k$-syllables in (9). More explicitly, in the free product case the two reduced words have the forms
$$
 \begin{aligned}
 z&=p_0\,s^k(u_1)\,p_1\ldots s^k(u_m)\,p_m,\\
 z'&=t_1(p_0)\,s^kf(u_1)\,t_1(p_1)\ldots s^kf(u_m)\,t_1(p_m),
 \end{aligned}
$$
where $m\ge1$, $u_i\in U_0\setminus\{1\}$, $p_i\in P_1$, $p_i\ne1$ for $0<i<m$, and at least one $p_i\ne1$. By the subgroup criterion in Section~\ref{sec:necessary}, the $W$-syllables of each reduced $t_1(p_i)$ lie in $Q$. No syllable of $t_1(p_i)$ cancels against a $V_k$-syllable, since $Q_1\le W\st U_0\st V_0$ and $k>0$. In the direct sum case, written additively, the expressions are
$$
 z=p+s^ku,\qquad z'=t_1(p)+s^kf(u),\qquad
 0\ne p\in P_1,\quad 0\ne u\in U_0.
$$

Neither orbit meets $W$, hence neither meets $P_1$. For a translate of $z$ to lie in $Q_1$, its $U_k$-syllables must move to $U_0$. The translate must therefore be $s^{-k}z$. Its non-identity $W$-syllables are in $s^{-k}P_1$, and membership in $Q_1$ would put them in $Q$, contrary to (8). For $z'$ the $V_k$-syllables likewise force the translate $s^{-k}z'$. If $U_0$ or $V_0$ occurs, the translate contains a syllable of index $-k$. Otherwise it has a non-identity $W$-syllable in $s^{-k}Q$, which cannot be in $Q$ by (8). Thus neither orbit meets $Q_1$. Both vertices are isolated in $\Gamma_1$, and neither meets an edge of Claim~1, whose ends have representatives in $Q_1$.

Finally no translate of $z$ can be a terminal point of such an edge, since it has no $V_l$-syllable. In every initial point the only index of a $U_l$-syllable is $k$, and in every terminal point the greatest index of a $V_l$-syllable is $k$. A translate between two initial points or two terminal points must therefore have exponent zero. Injectivity of $t_2$ proves Claim~2.

The claims prove admissibility and the assertion about old vertices. For all $x\in D$, including elements outside $\Omega$, the successive values under (5), using $t_2$ for $t$, are
$$
 \begin{gathered}
 s^ix,\quad\alpha(x),\quad s^k\alpha(x),\quad s^k\beta\tau(x),\\
 \beta\tau(x),\quad s^j\tau(x),\quad\tau(x).
 \end{gathered}
$$
For a list $\tau_h\colon D_h\to E_h$, $1\le h\le m$, take $L=\gen{P,Q,D_1,E_1,\ldots,D_m,E_m}$. The groups $L,L_1,L_2$ and the integers $i,j,k$ can all be chosen in the initial $W$, before any copies are adjoined. Thus the same word works in the separate extensions.
\end{proof}

\Needspace{10\baselineskip}
\begin{corollary}\label{cor:twouses}
Let $(N,e,s,t)$ be admissible.
\begin{enumerate}
\item If $x,y\in\Omega$ and $\orb x,\orb y$ are in different components, there is an extension and a word sending $x$ to $y$. On old vertices only these two components are joined.
\item Every isomorphism between finitely generated subgroups of $N$ agrees with a word in some extension. No old components are joined.
\end{enumerate}
\end{corollary}
\begin{proof}
For (1), write $x=ea$, $y=ec$. Use $P(a,1)\to P(c,1)$, $x\mapsto y$. Its only edge is the one prescribed, since $\gen x\cap\Omega=\{x\}$. For (2) a map of the first kind contributes no edge. Apply Lemma~\ref{lem:word} in each case.
\end{proof}

\Needspace{13\baselineskip}
\section{Skew braces without proper non-zero sub-skew braces}\label{sec:construction}

We now use the preceding extension lemmas to prove Theorem~A. In addition to transitivity on $\Omega$ and the prescribed isomorphisms between subgroups of $N$, we must ensure that every non-identity element generates the whole skew brace. The following lemma provides the requisite word restrictions.

\begin{lemma}\label{lem:force}
Let $(N,e,s,t)$ be admissible and let $x,y\ne1$ in $N$ satisfy $\gen x\cap\gen y=1$. There is an extension, an element $u$ in its enlarged group, a positive integer $n$ and words $w_1,w_2$ such that
$$
 w_1(e)=ex^n,\qquad w_1(x)=u,\qquad
 w_2(e)=eu,\qquad w_2(x)=y.
$$
In every regular completion of this extension, each sub-skew brace containing $x$ contains $y$.
\end{lemma}
\begin{proof}
The component of $\orb e$ is finite and each of its vertices meets $\gen{e,x}$ in a finite set by (3). Since the $ex^n$, $n\ge1$, are distinct, choose $n$ so that $\orb{ex^n}$ is outside that component. Use Lemma~\ref{lem:attach} with trivial amalgamated subgroup to adjoin independent copies $\gen{u_l}$, $l\in\Z$, with $s(u_l)=u_{l+1}$. Put $u=u_0$. On $P(1,\gen x)$ define
$$
 \begin{array}{c|cc}
     &e&x\\ \hline
 \tau_1&ex^n&u\\
 \tau_2&eu&y
 \end{array}
$$
These are isomorphisms of the second kind onto $P(x^n,\gen u)$ and $P(u,\gen y)$, since each non-identity element generates a copy of $\D$ in the notation of Section~\ref{sec:setup}.

The edges of $\tau_1$ have representatives $ex^q\longrightarrow ex^nu^q$, $q\in\D$. For $q=0$ the two components are distinct. For $q\ne0$ the ends belong to distinct new orbits, since $s^l(ex^nu^q)=s^l(ex^n)u_l^q$. They are isolated before adding the edges. Each orbit contains only finitely many of the arguments by (3), so the enlarged graph is a forest with finite components.

The orbits represented by $euy^r$, $r\in\D$, are distinct and are still isolated in this graph. Indeed each contains the new syllable $u$ at index zero in the indicated representative. Equality with another representative after a shift forces the shift to be zero, and then the exponents agree. For a coincidence with an end of an edge of $\tau_1$ we would likewise have
$$
 euy^r=ex^nu^q,\qquad\text{whence}\qquad y^r=x^n
$$
by the homomorphism fixing $W$ and killing all $u_l$. This contradicts $\gen x\cap\gen y=1$.

Apply Lemma~\ref{lem:word} to $\tau_1$. The vertices $\orb{euy^r}$ now lie in distinct components, none containing a vertex $\orb{ex^q}$. The edges of $\tau_2$ have representatives $ex^q\longrightarrow euy^q$. After contraction each source component is joined to finitely many distinct terminal components, each used just once and containing no source. The contracted graph is a union of finite stars and isolated vertices. Lemma~\ref{lem:word} therefore applies to $\tau_2$ as well.

In a regular completion, $w_1(e)=ex^n=g_{x^n}(e)$ and $w_2(e)=eu=g_u(e)$. Thus $w_1=g_{x^n}$ and $w_2=g_u$ by regularity. A sub-skew brace containing $x$ contains $x^n$, then $\lambda_{x^n}(x)=u$, and finally $\lambda_u(x)=y$.
\end{proof}

\begin{proof}[Proof of Theorem A]
We use $\D=\Q$ in case (i) and $\D=\Z$ in case (ii).

\smallskip
\noindent\emph{The initial groups.}
In the rational case take $R=\gen b$ of dimension one. In the group case take $R=T\st\gen b$ with $b$ of infinite order. Let $R_j$, $j\in\Z$, be copies of $R$, with $b\in R_0$. Put
$$
 W=\bigast_{j\in\Z}\bigl(\gen{e_j}\st R_j\bigr),\quad e=e_0,\quad
 N=\gen{e^{-1}e_j\ (j\ne0),\ R_j\ (j\in\Z)}.
$$
The maps on the factors given by $e_j\mapsto e^{-1}e_j$ and $e_j\mapsto ee_j$ for $j\ne0$, both fixing $e$ and all $R_j$ elementwise, extend to endomorphisms by the mapping property. Their composites fix the generators, so they are inverse automorphisms. Applying the first to the original decomposition gives $W=\gen e\st N$. In the group case the group $W$ is torsion-free by \cite[6.2.5]{Robinson}; in the rational case this follows from the direct sum decomposition. The isomorphisms shifting each factor to the factor of index one greater induce an endomorphism $s$ of $W$ by the mapping property. The inverse shift defines its inverse. For each integer $i$ we have
$s^i(e^{-1}e_j)=(e^{-1}e_i)^{-1}(e^{-1}e_{i+j})\in N$ and $s^i(R_j)=R_{i+j}$, so $s(N)=N$. A finite set of generators involves indices in some interval $[l,m]$. For $|i|\ge m-l+1$ the intervals $[l,m]$ and $[l+i,m+i]$ are disjoint, so (3) holds by the product decomposition of $W$. Start with $t\colon\gen e\to\gen{eb}$, $t(e)=eb$. The graph has just one edge, and $s^j(e)=e_j\ne eb$ for every $j$, so (4) holds.

\smallskip
\noindent\emph{The successive extensions.}
For each group $N$ which occurs we make the following requirements.
\begin{enumerate}
\renewcommand{\labelenumi}{\textnormal{(\alph{enumi})}}
\item For each $a\in N$, include $a$ in the domain and image of $t$, and join $\orb{ea}$ to the component of $\orb e$.
\item For each isomorphism $\varphi\colon A\to C$ between finitely generated subgroups of $N$, prescribe a word agreeing with $\varphi$ on $A$.
\item For each $x,y\in N\setminus\{1\}$ with $\gen x\cap\gen y=1$, prescribe the two words of Lemma~\ref{lem:force}.
\item For $\D=\Z$ and every $\varphi$ in (b), include an element $d$ such that $d^{-1}ad=\varphi(a)$ for all $a\in A$.
\end{enumerate}
For (a) use Lemma~\ref{lem:enlarge} and, if the components differ, Corollary~\ref{cor:twouses}(1). For (b) use Corollary~\ref{cor:twouses}(2). For (c) Lemma~\ref{lem:force} applies to the current group, since the two subgroups generated by $x,y$ have not changed. For (d) put $L=\langle A,C\rangle$. It is a finitely generated torsion-free group. By the Higman--Neumann--Neumann theorem \cite[6.4.5]{Robinson}, $L$ embeds in a torsion-free group in which some $d$ induces $\varphi$ by conjugation. Take just $R=\langle L,d\rangle$, which is countable. Lemma~\ref{lem:attach} with amalgamated subgroup $L$ puts a copy of $R$ in the enlarged group, fixing $L$ elementwise.

Each of the requirements, once met, persists under extension. There are only countably many at any stage, since an isomorphism in (b) is determined by two finite tuples, a generating tuple and its images. Let $N_0$ be the initial group. On obtaining $N_i$, list its requirements as $P_{i,1},P_{i,2},\ldots$. To pass from $N_n$ to $N_{n+1}$, meet in turn the requirements $P_{i,n+1-i}$ for $0\le i\le n$. Extra admissible extensions may be made at the end of each step. Every $P_{i,j}$ is met by step $i+j$.

\smallskip
\noindent\emph{The union.}
Put $N_\infty=\bigcup_{n\ge0}N_n$ and $W_\infty=\gen e\st N_\infty$. The union of the $s$-maps is an automorphism of $W_\infty$. By (a) the union of the $t$-maps has both domain and image $W_\infty$, since they contain $N_\infty$ and respectively $e$ and $eb$. For either union $g$ and any $u,v\in W_\infty$, choose a step $i$ whose map $g_i$ is defined at $u$ and $v$. Then $g(uv)=g_i(uv)=g(u)g(v)$, and $g(u)=g(v)$ implies $g_i(u)=g_i(v)$, whence $u=v$. Both maps induce automorphisms of $N_\infty$ and permutations of $eN_\infty$.

The graph of the union is connected by (a). A cycle would involve finitely many edges. At a stage containing all their arguments in the domain of $t$, their ends already have the same $s$-orbits as in the union, since $s$ and $s^{-1}$ preserve each old $W$. The cycle would therefore occur at that stage, contrary to (4). Lemma~\ref{lem:tree} gives a regular group $G=\langle s,t\rangle$ freely generated by $s,t$. Use (2) of Section~\ref{sec:setup} to define $B$.

Let $x,y\in N_\infty\setminus\{1\}$. Choose a stage containing both and put $L=\gen{x,y}$. By (3) of Section~\ref{sec:setup}, $z=s^j(x)$ satisfies $\gen z\cap L=1$ for $j\ge d(L)$. Requirement (c) for $(x,z)$ and $(z,y)$ gives $z\in\brgen x$ and $y\in\brgen z\subseteq\brgen x$. Thus $\brgen x=B$. Proposition~\ref{prop:necessary} gives $\ker\lambda=0$.

Each isomorphism of the kind specified in (b) between subgroups of the union occurs on some list, since the generators and their images occur at a common stage. Requirement (b) realises it by the restriction of a word in $G$, hence by some $\lambda_a$. For $\D=\Q$ an isomorphism of ordinary finitely generated additive subgroups extends uniquely to their rational spans. Indeed, if $v$ lies in the span, choose $n>0$ with $nv$ in the subgroup and set $\widetilde\varphi(v)=\varphi(nv)/n$. Two choices give the same value by passing to their product. A common denominator proves additivity and the extension of $\varphi^{-1}$ gives the inverse. The initial independent copies $R_j$ and countability give dimension $\aleph_0$.

For $\D=\Z$ the union is torsion-free and contains $T$. It is non-abelian since $b$ and $s(b)$ generate their free product. By (d) every isomorphism in (b) is induced by conjugation in $N_\infty$. In particular $x,y\ne1$ are conjugate, since this applies to the isomorphism $\langle x\rangle\to\langle y\rangle$, $x\mapsto y$. A non-trivial normal subgroup contains that whole conjugacy class and hence is $N_\infty$.
\end{proof}

\section{Simple solutions of the Yang--Baxter equation}\label{sec:solutions}

We prove Theorem~B(1) by establishing a criterion for the restriction of the solution associated with a skew brace to its non-zero elements to be simple. The criterion will also allow us to distinguish solutions arising from non-isomorphic skew braces in the proof of Theorem~C.

We return to additive notation for $(B,+)$, with $\inv a$ denoting the inverse of $a$ in $(B,\circ)$. A \emph{solution} is a non-empty set $X$ and a bijection $r\colon X^2\to X^2$ such that
$$
 (r\times\id_X)(\id_X\times r)(r\times\id_X)
 =(\id_X\times r)(r\times\id_X)(\id_X\times r).
$$
Write $r(x,y)=(\sigma_x(y),\tau_y(x))$. The solution is \emph{non-degenerate} when all $\sigma_x,\tau_x$ are permutations, and \emph{involutive} when $r^2=1$. In the non-degenerate case the $\sigma_x$ and $\tau_x$ are called the \emph{left permutations} and \emph{right permutations}, respectively. It is \emph{indecomposable} when the group generated by the left and right permutations is transitive, and \emph{irretractable} when $(\sigma_x,\tau_x)=(\sigma_y,\tau_y)$ implies $x=y$. In our examples the left permutations alone act transitively and already distinguish the elements.

A \emph{morphism} $f\colon(X,r)\to(Y,r')$ satisfies $(f\times f)r=r'(f\times f)$. An \emph{epimorphism} is a surjective morphism. A non-degenerate solution with $|X|>1$ is \emph{simple} if every epimorphism onto a non-degenerate solution is an isomorphism or has one-element image.

By Guarnieri and Vendramin \cite[Theorem~3.1]{GV}, the solution associated with a skew brace $B$ is non-degenerate and is given by
$$
 r_B(x,y)=(u,\lambda_u^{-1}(-(x\circ y)+x+(x\circ y))),
 \qquad u=\lambda_x(y). \eqnumber{10}
$$
In fact, writing $x\circ y=x+u$ gives $-(x\circ y)+x+(x\circ y)=-u+x+u$. The set $X=B\setminus\{0\}$ is closed under the permutations in (10), since $r_B(x,0)=(0,x)$ and $r_B(0,y)=(y,0)$. These formulas also show that $r_B$ permutes the complement of $X^2$. Thus the restriction is a non-degenerate solution. It is involutive precisely when $(B,+)$ is abelian, by \cite[Theorem~3.1]{GV}, since $r_B^2$ fixes every pair with a zero entry.

For finite non-trivial simple braces, Ced\'o and Okni\'nski \cite[Theorem~5.1]{CO} proved the simplicity of the solution on a $\lambda$-orbit generating the additive group. Colazzo, Jespers, Kubat and Van Antwerpen \cite[Theorem~3.3]{CJKV} give a simplicity criterion for finite non-degenerate solutions for which $x\mapsto(\sigma_x,\tau_x)$ is non-constant. The following criterion uses only the left permutations and applies to an infinite orbit.

\Needspace{8\baselineskip}
\begin{proposition}\label{prop:simple}
Let $B$ be an infinite skew brace without proper non-zero sub-skew braces. Suppose that $\lambda(B)$ is transitive on $X=B\setminus\{0\}$. Then the solution associated with $B$ restricts to a non-degenerate simple, indecomposable and irretractable solution on $X$. Every isomorphism between two solutions obtained in this way from skew braces with these properties extends uniquely to a skew brace isomorphism.
\end{proposition}
\begin{proof}
By Proposition~\ref{prop:necessary}, $\lambda$ is faithful. Since every $\lambda_a$ fixes $0$, restriction to $X$ is faithful too. Also $\lambda_0=1$, so the left permutations generate the restriction of $\lambda(B)$. This proves indecomposability and irretractability.

Let $f\colon(X,r)\to(Y,r')$ be an epimorphism with $|Y|>1$. Write $\sigma'_z$ for the left permutation at $z$ in $Y$. Put
$$
 K=\{a\in B:f\lambda_a=f\},\qquad
 f\lambda_x=\sigma'_{f(x)} f\quad(x\in X).
$$
Here $\lambda_a$ is restricted to $X$. Since $f\lambda_a=f$ implies $f\lambda_a^{-1}=f$, for $a,b\in K$ we obtain
$f\lambda_{\inv a\circ b}=f\lambda_a^{-1}\lambda_b=f\lambda_b=f$.
Thus $K$ is a multiplicative subgroup. If $x,y\in X$ and $f(x)=f(y)$ then $f\lambda_x=f\lambda_y$, so $x\in K$ if and only if $y\in K$.

Fix $a\in K$. For $c\ne0$, $f(\lambda_a(c))=f(c)$, whence $c\in K$ if and only if $\lambda_a(c)\in K$. This equivalence holds also for $c=0$. Hence $\lambda_a(K)=K$, and
$$
 K=a\circ K=a+\lambda_a(K)=a+K\qquad(a\in K).
$$
Thus $K$ is an additive subgroup. Indeed $a+K\subseteq K$ gives closure under addition and $0\in a+K$ gives $-a\in K$. It follows that $K$ is a sub-skew brace. If $K=B$, then for any $x,y\in X$ we can choose $a$ with $\lambda_a(x)=y$ and get $f(y)=f(x)$, contrary to surjectivity and $|Y|>1$. Thus $K=0$. Now
$$
 f(x)=f(y)\ \Longrightarrow\ f\lambda_x=f\lambda_y\
 \Longrightarrow\ x\circ\inv y\in K\
 \Longrightarrow\ x=y .
$$
Thus $f$ is an isomorphism.

Finally let $f$ be an isomorphism between two restricted solutions and set $f(0)=0$. Use $\circ'$ and $\lambda'$ for multiplication and the action in the second skew brace, retaining $+$ for both additive laws. We have $f\lambda_a f^{-1}=\lambda'_{f(a)}$ also at zero and for $a=0$. Therefore
$$
 \lambda'_{f(a\circ b)}
 =f\lambda_a\lambda_b f^{-1}
 =\lambda'_{f(a)}\lambda'_{f(b)}
 =\lambda'_{f(a)\circ' f(b)}.
$$
Faithfulness gives $f(a\circ b)=f(a)\circ' f(b)$. Since $a+b=a\circ\lambda_a^{-1}(b)$, we obtain
$f(a+b)=f(a)\circ'(\lambda'_{f(a)})^{-1}f(b)=f(a)+f(b)$. Uniqueness follows because a skew brace isomorphism fixes zero.
\end{proof}

\Needspace{8\baselineskip}
\begin{proof}[Proof of Theorem B(1)]
Let $B$ satisfy Theorem~A. Since $(B,+)$ is torsion-free, for any $x,y\ne0$ the mapping $nx\mapsto ny$ is an isomorphism between the infinite cyclic additive subgroups generated by $x$ and $y$. By Theorem~A(2), some $\lambda_a$ extends this isomorphism, so $\lambda_a(x)=y$. Thus $\lambda(B)$ is transitive on $X=B\setminus\{0\}$ and Proposition~\ref{prop:simple} applies. As $\lambda$ is faithful, the group of left permutations is isomorphic to $(B,\circ)\simeq F_2$. By the discussion following (10), the restricted solution is involutive if and only if $(B,+)$ is abelian.
\end{proof}

\section{Structure groups and their finite residuals}\label{sec:structure}

We prove Theorem~B(2). We first describe the structure group as a split extension of a subgroup of a permutation module by the group of left permutations. We then determine its finite residual and its derived quotient using the transitivity of the latter group on ordered independent quadruples.

If $G$ is a finitely generated torsion-free abelian-by-finite group, then $G$ is residually finite, as asserted in the introduction. Indeed, take an abelian normal subgroup $A$ of finite index. By \cite[1.6.11]{Robinson}, $A$ is finitely generated, so $A\simeq\Z^d$ for some $d$. Elements outside $A$ survive in $G/A$. If $1\ne a\in A$, choose $n$ greater than the absolute value of a non-zero coordinate of $a$. Then $a\notin A^n$, and $A^n$ is characteristic in $A$, hence normal in $G$, with $[G:A^n]=[G:A]n^d$. Thus $a$ survives in the finite quotient $G/A^n$.

Let $(X,r)$ be a non-degenerate involutive solution. Its \emph{structure group} is
$$
 G(X,r)=\langle g_x\ (x\in X)\mid
 g_xg_y=g_{\sigma_x(y)}g_{\tau_y(x)}\ (x,y\in X)\rangle.
$$
We use the description of Etingof, Schedler and Soloviev \cite[Propositions~2.4 and 2.5]{ESS} in the form stated for left actions by Ced\'o \cite[pp.~58--60]{Cedo}. Let $M=\bigoplus_{x\in X}\Z[x]$ be free abelian on the symbols $[x]$. There is a brace structure on $G=G(X,r)$ with additive group $M$, in which $g_x$ corresponds to $[x]$. If $\theta\colon G\to\Sym(X)$ sends $g_x$ to $\sigma_x$, then
$$
 g\circ m=g+\theta(g)m,\qquad
 \theta(g)[x]=[\theta(g)(x)]\qquad(g\in G,\ m\in M,\ x\in X).
$$
The \emph{permutation brace} $\Gcal(X,r)$ is the quotient of this brace by $\ker\theta$. Its multiplicative group is $\theta(G)$. We write $\circ$ for multiplication in a brace and use juxtaposition in a semidirect product.

\Needspace{8\baselineskip}
\begin{proposition}\label{prop:structure}
Let $B$ be a brace with $\ker\lambda=0$ and $H=\lambda(B)$ a free group. Let $X=B\setminus\{0\}$ be non-empty, $r=r_B|_{X^2}$ and $M=\bigoplus_{x\in X}\Z[x]$. Define $\epsilon\colon M\to(B,+)$ by $\epsilon([x])=x$ and put $K=\ker\epsilon$. Then
$$
 \Gcal(X,r)\simeq B,\qquad G(X,r)\simeq K\rtimes H,
 \qquad h[x]=[h(x)]\quad(h\in H,\ x\in X).
$$
The action on $K$ is the restriction of the indicated action on $M$.
\end{proposition}
\begin{proof}
Identify $H$ with its restriction to $X$. Since $\sigma_x=\lambda_x|_X$ and $\lambda_0=1$, we have $\theta(G)=H$. For $h\in H$, $\epsilon(h[x])=h(x)=h\epsilon([x])$, whence $\epsilon(hm)=h\epsilon(m)$ for all $m\in M$.

Put $V=(B,+)$. Since $\epsilon(hm)=h\epsilon(m)$, the map
$$
 M\rtimes H\longrightarrow V\rtimes H,\qquad
 (m,h)\longmapsto(\epsilon(m),h)
$$
is a homomorphism. Indeed the first coordinate of the image of $(m,h)(n,k)$ is $\epsilon(m+hn)=\epsilon(m)+h\epsilon(n)$. Under the embeddings $g\mapsto(g,\theta(g))$ and $a\mapsto(a,\lambda_a)$ of the two multiplicative groups, this homomorphism sends $([x],\sigma_x)$ to $(x,\lambda_x)$. The first pairs generate the embedded copy of $G$ and the second pairs constitute all non-identity elements of the embedded copy of $(B,\circ)$. Thus the image of the former group is the latter group. Comparing coordinates gives
$$
 \theta(g)=\lambda_{\epsilon(g)},\qquad
 \epsilon(g\circ h)=\epsilon(g)\circ\epsilon(h).
$$
Hence $\epsilon$ is an epimorphism of braces. Faithfulness of $\lambda$ gives $\ker\theta=K$ and therefore $\Gcal(X,r)\simeq B$.

For $k,l\in K$, $\theta(k)=1$ gives $k\circ l=k+l$. For $g\in G$ and $k\in K$, we have $\theta(g\circ k)=\theta(g)$, so
$$
 g\circ k\circ\inv g
 =g+\theta(g)k+\theta(g)\inv g=\theta(g)k.
$$
Choose in $G$ one preimage of each member of a free basis of $H$. These choices determine a homomorphism $\iota\colon H\to G$ with $\theta\iota=\id_H$. Thus $K\cap\iota(H)=1$ in multiplicative notation and $g\iota(\theta(g))^{-1}\in K$ for every $g\in G$. This gives the asserted splitting and action.
\end{proof}

The finite residual can be calculated using only the action on independent quadruples. We give the group-theoretic statement separately.

\begin{proposition}\label{prop:residual}
Let $V$ be a rational vector space of countably infinite dimension and $H\le\Aut(V)$ a residually finite group transitive on the ordered linearly independent quadruples of $V$. Put $X=V\setminus\{0\}$ and let $H$ act on $M=\bigoplus_{x\in X}\Z[x]$ by $h[x]=[h(x)]$. Define homomorphisms $\epsilon\colon M\to V$ and $\eta\colon M\to\Z$ by $\epsilon([x])=x$ and $\eta([x])=1$. If $K=\ker\epsilon$ and $G=K\rtimes H$, then
$$
 \FinRes G=[K,H]=K\cap\ker\eta,\qquad
 G/\FinRes G\simeq\Z\times H,\qquad G/G'\simeq\Z\times H/H'.
$$
Both $K$ and $[K,H]$ are free abelian of countably infinite rank. For any independent pair $x,y$ the elements of $H$ together with $[x]+[y]-[x+y]$ generate $G$.
\end{proposition}
\begin{proof}
Write $[0]=0$ and $d(x,y)=[x]+[y]-[x+y]$ for $x,y\in V$. Let $\mathcal P$ denote the set of ordered independent pairs.

\smallskip
\noindent\emph{Claim 1.} $K$ is generated by the elements $d(x,y)$ with $(x,y)\in\mathcal P$.

Let $D$ be generated by all $d(x,y)$. Then $D\le K$. The induced map $M/D\to V$ has inverse $x\mapsto[x]+D$, since the latter map is additive and the two composites fix $V$ and the generators of $M/D$, respectively. Thus $D=K$. We have $d(x,0)=d(0,x)=0$. For dependent $x,y\ne0$ take $z\notin\Q x$. On expanding the right side we get
$$
 d(x,y)=d(y,z)+d(x,y+z)-d(x+y,z).
$$
The first two pairs are independent and so is the last unless $x+y=0$, when its term vanishes. This proves Claim~1. Each independent pair extends to an independent quadruple, so $H$ is transitive on $\mathcal P$. Since $h d(x,y)h^{-1}=d(hx,hy)$ in $G$, the indicated generators form one orbit under conjugation by $H$. Hence $G=\langle H,d(x,y)\rangle$ for any $(x,y)\in\mathcal P$.

\smallskip
\noindent\emph{Claim 2.} If $L\trianglelefteq G$ and $[G:L]<\infty$, then $[K,H]\le L$.

Put $m=[G:L]$. Choose $2m+2$ independent vectors and group them into $m+1$ ordered pairs. For $\mathbf u=(x,y)$ write $d(\mathbf u)=d(x,y)$. Two of the pairs, say $\mathbf u,\mathbf v$, satisfy $d(\mathbf u)L=d(\mathbf v)L$, since $G/L$ has just $m$ elements.

Let $\mathbf a,\mathbf b$ together form an independent quadruple. Some $h\in H$ sends $(\mathbf u,\mathbf v)$ to $(\mathbf a,\mathbf b)$. Conjugating the equality in $G/L$ by $hL$ gives
$$
 d(\mathbf a)L=h\,d(\mathbf u)h^{-1}L=h\,d(\mathbf v)h^{-1}L=d(\mathbf b)L .
$$
For arbitrary $\mathbf a,\mathbf b\in\mathcal P$, extend a basis of the span of the four entries by two further independent vectors. If $\mathbf c$ is this new pair, then $d(\mathbf a)L=d(\mathbf c)L=d(\mathbf b)L$. Thus all the generators in Claim~1 have the same image in $G/L$. Conjugation by $H$ permutes them, so it centralises the image of $K$. This proves Claim~2.

\smallskip
\noindent\emph{Claim 3.} Put $J=[K,H]$. Then $J=K\cap\ker\eta$ and $G/J\simeq\Z\times H$.

Fix $(x,y)\in\mathcal P$ and put $d=d(x,y)$. By Claim~1, $K/J=\langle d+J\rangle$. Now $\eta(h(k))=\eta(k)$ since $h\in H$ permutes the basis of $M$, so $\eta$ kills every $h(k)-k$ and therefore $J$. Since $\eta(d)=1$, the induced map $K/J\to\Z$ is an isomorphism. This gives $J=K\cap\ker\eta$. In $G/J$ the action of $H$ on $K/J$ is trivial, giving Claim~3.

A non-identity pair in $\Z\times H$ survives in a finite quotient of one of its factors. Consequently $\FinRes G\le J$, and Claim~2 gives the opposite inclusion. Also $J\le G'$, so $G/G'$ is the abelianisation of $G/J$, namely $\Z\times H/H'$.

Finally $K$ and $J$ are subgroups of a free abelian group of countable rank and hence free abelian of at most countable rank \cite[4.2.3]{Robinson}. For a basis $e_1,e_2,\ldots$ of $V$ the elements $[e_i]+[-e_i]$ lie in $K$ and are independent, since their supports are disjoint. For $k\in K$ we have $k-\eta(k)d\in J$, and $nd\in J$ implies $n=\eta(nd)=0$. Hence $K=J\oplus\Z d$, so $J$ also has countably infinite rank.
\end{proof}

\Needspace{10\baselineskip}
\begin{proof}[Proof of Theorem B(2)]
In case (i) of Theorem~A put $H=\lambda(B)\simeq F_2$. The map sending the entries of one ordered independent quadruple to the corresponding entries of another extends linearly to an isomorphism of their spans. Restriction to the subgroups generated by the four entries and Theorem~A(2) give an element of $H$ with these values. Also $H$ is residually finite by \cite[6.1.9]{Robinson}. Thus Propositions~\ref{prop:structure} and~\ref{prop:residual} apply. Since $F_2\simeq\Z\ast\Z$, the group $H$ is torsion-free by \cite[6.2.5]{Robinson}. If an element of $G$ has finite order its image in $H$ is trivial, so it lies in the torsion-free group $K$ and is the identity. A free basis of $H$ together with one $d(x,y)$ generates $G$. On the other hand $H/H'\simeq\Z^2$ by the defining property of a free group. Hence $G/G'\simeq\Z^3$, which maps onto the elementary abelian group of order $8$. The latter has dimension three over $\Z/2\Z$ and requires three generators.
\end{proof}

\section{Non-isomorphic skew braces and solutions}\label{sec:many}

To prove Theorem~C, we make two different choices at each stage of the construction in Section~\ref{sec:construction}. We shall distinguish the resulting skew braces by relations between the additive and multiplicative operations on the elements corresponding to the two free generators. We again write the operation of $N$ multiplicatively, with identity $1$, and use the notation for admissible data and their extensions introduced in Sections~\ref{sec:setup} and~\ref{sec:prescribing}.

\begin{lemma}\label{lem:branch}
Every admissible $(N,e,s,t)$ has two extensions with a common element $u\ne1$ and common words $v,w$ in the two generators such that $v(e)=eu$ in both extensions, while $w(e)=eu^2$ in the first and $w(e)=eu^3$ in the second.
\end{lemma}
\begin{proof}
Adjoin $\gen{u_l}$ for $l\in\Z$ by Lemma~\ref{lem:attach} with trivial amalgamated subgroup and put $u=u_0$. The vertices represented by $eu,eu^2,eu^3$ are isolated, distinct from $\orb e$ and pairwise distinct. In fact $s^j(eu^m)=s^j(e)u_j^m$, so an equality with $eu^n$ for $m,n\in\{1,2,3\}$ gives $j=0$ and $m=n$. Corollary~\ref{cor:twouses}(1) gives a word $v$ sending $e$ to $eu$ and leaves the other two components separate from the component of $\orb e$. Now take the two maps from $\gen e$ sending $e$ to $eu^2$ and $eu^3$ respectively. Each adds just one edge joining different components. The last assertion of Lemma~\ref{lem:word} supplies the same word $w$ in the two extensions.
\end{proof}

\begin{proof}[Proof of Theorem C]
Index the successive choices by finite strings of zeros and ones. At a string of length $n$ meet the $n+1$ requirements for the next step, using the lists already chosen along the string. Use the two extensions of Lemma~\ref{lem:branch} for its two successors. Each infinite sequence yields an ascending sequence satisfying all the requirements of Theorem~A.

Distinguish in each resulting skew brace the ordered pair $(a,b)$ defined by $s(e)=ea$, $t(e)=eb$. If $p$ is a group word, write $p_\circ(a,b)$ for its value in the multiplicative group. From (2) we have $p(s,t)(e)=e\,p_\circ(a,b)$. At the first place where two sequences differ, the common words $v,w$ of Lemma~\ref{lem:branch} give, in additive notation,
$$
 w_\circ(a,b)=2v_\circ(a,b)\quad\text{or}\quad
 w_\circ(a,b)=3v_\circ(a,b),\qquad v_\circ(a,b)\ne0.
$$
The equalities persist in the unions and cannot both hold, by cancellation. An isomorphism preserving the ordered pair would carry the first equality into the second skew brace, where it is false. There are $2^{\aleph_0}$ isomorphism classes with a distinguished pair. Each countable skew brace admits only countably many pairs. If $\kappa$ is the number of unmarked classes obtained, then
$2^{\aleph_0}\le\kappa\aleph_0$ and $\kappa\le2^{\aleph_0}$. Hence $\kappa=2^{\aleph_0}$. By Theorem~B(1), the corresponding solutions are simple, indecomposable and irretractable. By Proposition~\ref{prop:simple}, an isomorphism between any two of these solutions extends to an isomorphism of the skew braces. Thus in each case there are $2^{\aleph_0}$ pairwise non-isomorphic solutions as well. In case (ii) the initial group contains the prescribed group $T$, and all the extensions contain the initial group.
\end{proof}

\Needspace{10\baselineskip}
\section*{Acknowledgements}
The author is supported by GNSAGA (INdAM) and is a member of the non-profit association AGTA -- Advances in Group Theory and Applications (\url{https://www.advgrouptheory.com}).
Funded by the European Union -- Next Generation EU, Missione 4 Componente 1 CUP B53D23009410006, PRIN 2022 -- 2022PSTWLB -- Group Theory and Applications.
The author used OpenAI's ChatGPT for discussions on the subject, exploration of possible approaches, and assistance with drafting and revising the manuscript. The mathematical assessment, the final exposition and responsibility for the content remain with the author.

\Needspace{10\baselineskip}

\end{document}